\documentclass[10pt]{amsart}

\usepackage{amsmath}
\usepackage{amssymb}
\usepackage{bm}
\usepackage{graphicx}
\usepackage{color}
\usepackage{xcolor}
\usepackage{hyperref}
\definecolor{MITred}{RGB}{163,31,52}
\hypersetup{
  colorlinks=true,
  linkcolor=MITred,
  citecolor=MITred,
  urlcolor=MITred
}
\usepackage{url}
\usepackage{fancyhdr}
\usepackage{mathtools}
\usepackage{stmaryrd}
\usepackage{calrsfs}

\newtheorem*{maintheorem*}{Main Theorem}
\newtheorem{theorem}{Theorem}[section]
\newtheorem{prop}[theorem]{Proposition}

\newtheorem{lemma}[theorem]{Lemma}
\newtheorem{cor}[theorem]{Corollary}
\theoremstyle{definition}
\newtheorem{definition}[theorem]{Definition}

\newtheorem{example}[theorem]{Example}

\newtheorem{question}[theorem]{Question}
\numberwithin{equation}{section}

\newcommand{\ff}{\mathbb{F}}
\newcommand{\nn}{\mathbb{N}}

\newcommand{\qq}{\mathbb{Q}}
\newcommand{\rr}{\mathbb{R}}
\newcommand{\zz}{\mathbb{Z}}

\providecommand\ldb{\llbracket}
\providecommand\rdb{\rrbracket}

\newcommand{\supp}{\text{supp}}



\begin{document}

\mbox{}
\title{On the ascent of the Goldbach property to semidomains of Laurent series}

\author{Felix Gotti}
\address{Department of Mathematics\\MIT\\Cambridge, MA 02139}
\email{fgotti@mit.edu}

\author{Marly Gotti}
\address{iMath-Lab\\Cambridge, MA 02139}
\email{marlygotti@imath-lab.com}

\author{Leo Hong}
\address{Department of Mathematics\\MIT\\Cambridge, MA 02139}
\email{lhong6@charlotte.edu}

\author{Aarush Kulkarni}
\address{MIT PRIMES\\Cambridge, MA 02139}
\email{aarushkulkarni26@gmail.com}

\author{Advaith Mopuri}
\address{Department of Mathematics\\MIT\\Cambridge, MA 02139}
\email{advaith.mopuri@gmail.com}

\author{Harold Polo}
\address{Department of Mathematics\\Clemson University\\Clemson, SC 29634}
\email{haroldpolo@imath-lab.com}

\author{Richard Wang}
\address{MIT PRIMES\\Cambridge, MA 02139}
\email{richardcwang2020@gmail.com}

\author{Lawrence Zhou}
\address{Portland State University\\Portland, OR 97201}
\email{zhoulaw@pdx.edu}

\date{\today}

\begin{abstract}
  A semidomain is a subsemiring of an integral domain, and a semidomain $S$ is additively reduced if $0$ is the only invertible element of its additive monoid. We say that $S$ satisfies the Goldbach property if $2s$ is the sum of two multiplicative irreducibles for every nonzero nonunit $s \in S$, and that $S$ satisfies the strong Goldbach property if every nonzero nonunit of $S$ is the sum of two multiplicative irreducibles. In this paper, we study the ascent of both properties from an additively reduced semidomain $S$ to the semidomains of Laurent polynomials and Laurent series with coefficients in $S$. When $S$ is additively Furstenberg, we characterize when every nonzero Laurent series with coefficients in $S$ that is not a monomial is the sum of at most two irreducibles, which gives a positive answer to a conjecture of Kaplan and Polo. As a consequence, the Goldbach property ascends from $S$ to both semidomains provided that the additive atoms of $S$ are units. We also provide a sufficient condition, in terms of coprime decompositions, for the Goldbach property to ascend to semidomains of Laurent series, and we use it to prove that, for every additively reduced semifield $F$, the semidomains of Laurent polynomials and Laurent series with coefficients in $F$ satisfy the strong Goldbach property. We conclude with an ascent result for semidomains of Laurent polynomials with coefficients in semisubtractive semidomains.
\end{abstract}
\medskip

\maketitle

\bigskip
%%%%%%%%%%%%%%%%%%%%%%
%%%%%%%%%%%%%%%%%%%%%%
\section{Introduction}
\label{sec:intro}

The Goldbach conjecture, which was posed by Goldbach back in 1742 in his correspondence with Euler~\cite{cG1843}, is one of the most important problems in number theory. There are two classical versions of the Goldbach conjecture. The binary Goldbach conjecture states that every even integer greater than $2$ can be written as the sum of two primes, while the ternary version states that every odd integer greater than $5$ can be written as the sum of three primes. The latter was established by Helfgott~\cite{hH15}, whose proof is based on previous work by Hardy and Littlewood~\cite{HL23} and by Vinogradov~\cite{iV37}. On the other hand, the binary Goldbach conjecture remains open, although it is known that every even integer $n$ with $2 < n < 4 \cdot 10^{18}$ can be written as the sum of two primes~\cite{OHP14}. The Goldbach conjecture has been generalized to the setting of integral domains, where irreducibles are used instead of primes. In this setting, given an integral domain $R$, one can ask whether every element of $R$ (perhaps satisfying a certain parity condition) can be written as the sum of a bounded number of irreducibles. In this direction, polynomial rings have received a great deal of attention (see~\cite{EH91,aB14,CG21} for polynomial rings over finite fields and~\cite{fS06,mK10,pP11,dH65} for polynomial rings over $\zz$ and over other Noetherian domains).
\smallskip

A semiring is a nonempty set endowed with two binary operations, an addition and a multiplication, satisfying all the conditions in the definition of a commutative ring with identity except perhaps for the existence of additive inverses, while a semidomain is a subsemiring of an integral domain. The arithmetic of a semidomain is determined by its additive and multiplicative monoids as well as by the interactions between them (see, for instance, \cite{GP23,CG22,FGL25}). As the Goldbach conjecture only involves sums of positive integers, additively reduced semidomains (i.e., semidomains whose additive monoids contain no nonzero invertible elements) are a natural setting for Goldbach-type questions. For instance, Liao and Polo~\cite{LP24} proved that every Laurent polynomial $f \in \nn_0[x^{\pm 1}]$ that is not a monomial and satisfies $f(1) > 3$ is the sum of two multiplicative irreducibles. Later, Kaplan and Polo~\cite{KP25} gave a proof of the same result that does not rely on the distribution of primes, and they also extended it to Laurent polynomials in several variables. More generally, they characterized the additively reduced semidomains $S$ whose additive monoids are atomic and such that every Laurent polynomial in $S[x^{\pm 1}]$ that is not a monomial is the sum of at most two multiplicative irreducibles~\cite[Theorem~3.6]{KP25}. In the same paper, they proved that if, in addition, the additive atoms of $S$ are the units of $S$, then every nonzero Laurent series in $S \ldb x^{\pm 1} \rdb$ that is not a monomial is the sum of at most three multiplicative irreducibles~\cite[Theorem~4.4]{KP25}, and they conjectured that the same holds if we replace three by two~\cite[Conjecture~4.7]{KP25}. More recently, Li, Mopuri, and Zhang~\cite{LMZ26} established Goldbach-type theorems in the setting of group semidomains.
\smallskip

In this paper, we study Goldbach-type questions in the setting of additively reduced semidomains. We say that an additively reduced semidomain $S$ satisfies the Goldbach property (resp., the strong Goldbach property) provided that, for every nonzero nonunit $s \in S$, the element $2s$ (resp., the element $s$) is the sum of two multiplicative irreducibles. Observe that the binary Goldbach conjecture holds if and only if $\nn_0$ satisfies the Goldbach property. It follows directly from the definitions that the strong Goldbach property implies the Goldbach property, while the converse does not hold. As the first main result of this paper, we give a positive answer to~\cite[Conjecture~4.7]{KP25} under a condition weaker than additive atomicity, namely, that $S$ is additively Furstenberg, which means that every nonzero element of $S$ is divisible by an atom in the additive monoid of $S$ (Theorem~\ref{thm:Goldbach for Laurent series}). Then we study the ascent of the Goldbach property from $S$ to both $S[x^{\pm 1}]$ and $S \ldb x^{\pm 1} \rdb$. As a consequence of Theorem~\ref{thm:Goldbach for Laurent series}, we obtain that the Goldbach property ascends to both $S[x^{\pm 1}]$ and $S \ldb x^{\pm 1} \rdb$ provided that $S$ is additively Furstenberg and every additive atom of $S$ is a unit (Corollary~\ref{cor:Goldbach ascent}). We also prove that the Goldbach property ascends to $S \ldb x^{\pm 1} \rdb$ provided that, for any nonzero $a,b \in S$ and any nonzero nonunit $s \in S$, we can write $2s = p+q$ for some multiplicative irreducibles $p$ and $q$ such that $p$ and $a$ are coprime and $q$ and $b$ are coprime (Proposition~\ref{prop:coprime Goldbach ascent}). In particular, if every nonzero element of $S$ is a unit, then both $S[x^{\pm 1}]$ and $S \ldb x^{\pm 1} \rdb$ satisfy the strong Goldbach property (Corollary~\ref{cor:semifields}). Finally, we prove that if $S$ satisfies certain conditions, including that every multiplicative irreducible of $S$ is the sum of two coprime elements, then the Goldbach property ascends to $S[x^{\pm 1}]$, perhaps with the exception of those trinomials whose support is an arithmetic progression (Theorem~\ref{thm:semisubtractive ascent}).
\smallskip

This paper is organized as follows. In Section~\ref{sec:background}, we briefly review the notation and terminology we will use throughout this paper. In Section~\ref{sec:Goldbach properties}, we introduce the Goldbach and the strong Goldbach properties, and we exhibit examples showing that they are not equivalent. In Section~\ref{sec:Laurent series}, we establish our first main result, whose proof is based on the parity of the exponents in the supports of Laurent series. Finally, in Section~\ref{sec:ascent}, we study the ascent of the Goldbach property to semidomains of Laurent polynomials and Laurent series, and we conclude with an open question.

\bigskip
%%%%%%%%%%%%%%%%%%%%
%%%%%%%%%%%%%%%%%%%%
\section{Background}
\label{sec:background}

In this section, we introduce most of the notation and terminology we will use throughout this paper. Background in semiring theory can be found in~\cite{jG99}, while background in atomicity and factorization theory can be found in~\cite{GH06}.

\smallskip
%%%%%%%%%%%%%%%%
\subsection{General Notation}

As is customary, $\zz$, $\qq$, and $\rr$ will denote the sets of integers, rational numbers, and real numbers, respectively. We let $\nn$ and $\nn_0$ denote the sets of positive and nonnegative integers, respectively. For $a,b \in \zz$, we let $\ldb a,b \rdb$ denote the set of integers between $a$ and $b$, i.e.,
\[
  \ldb a,b \rdb := \{n \in \zz : a \le n \le b\}.
\]
Observe that $\ldb a,b \rdb$ is empty when $a > b$. For $X \subseteq \rr$ and $r \in \rr$, we set $X_{\ge r} := \{x \in X : x \ge r\}$.

\medskip
%%%%%%%%%%%%%%%%%%%
\subsection{Commutative Monoids}

Although a monoid is usually defined to be a semigroup with an identity element, for the purposes of this paper the term \emph{monoid} refers to a cancellative and commutative semigroup with an identity element. Unless we specify otherwise, we use multiplicative notation for monoids. Let $M$ be a monoid with identity element $1$. The \emph{group of units} of~$M$ is the abelian group consisting of all invertible elements of~$M$, which is denoted by $M^\times$. We say that $M$ is \emph{reduced} if the group of units of $M$ is trivial. For $a,b \in M$, we say that $a$ \emph{divides} $b$ in $M$ and write $a \mid_M b$ if there exists $c \in M$ such that $b = ac$ (when $M$ is the multiplicative monoid of nonzero integers, we simply write $a \mid b$). If both relations $a \mid_M b$ and $b \mid_M a$ hold, then $a$ and $b$ are called \emph{associates}. A submonoid $N$ of $M$ is called a \emph{divisor-closed submonoid} if every divisor in $M$ of an element of $N$ belongs to $N$.
\smallskip

An element $a \in M \setminus M^\times$ is called an \emph{atom} (or an \emph{irreducible}) if for all $b,c \in M$, the equality $a = bc$ implies that $M^\times \cap \{b,c\}$ is nonempty. We let $\mathcal{A}(M)$ denote the set consisting of all the atoms of $M$. One can readily verify that if $N$ is a divisor-closed submonoid of $M$, then $\mathcal{A}(N) = \mathcal{A}(M) \cap N$. An element $b \in M$ is called \emph{atomic} if either $b$ is a unit or $b$ factors into finitely many atoms (allowing repetitions). Following Cohn~\cite{pC68}, we say that $M$ is \emph{atomic} if every element of $M$ is atomic. Following Clark~\cite{pC17}, we say that $M$ is \emph{Furstenberg} if every non-invertible element of $M$ is divisible by an atom (see also~\cite{nL19}). It follows directly from the definitions that every atomic monoid is Furstenberg. Following Coykendall, Dobbs, and Mullins~\cite{CDM99}, we say that $M$ is \emph{antimatter} if $\mathcal{A}(M)$ is empty.
\smallskip

Let $X$ be a nonempty subset of $M$. An element $d \in M$ is called a \emph{common divisor} of $X$ if $d \mid_M x$ for all $x \in X$. A common divisor $d \in M$ of $X$ is called a \emph{greatest common divisor} (GCD) of $X$ if every other common divisor of $X$ divides $d$. We let $\gcd_M(X)$ denote the set of all GCDs of $X$, dropping the subscript $M$ when we see no risk of ambiguity. We say that $a,b \in M$ are \emph{coprime} if $1 \in \gcd(a,b)$ or, equivalently, if every common divisor of $a$ and $b$ is a unit.

\medskip
%%%%%%%%%%%%%%%%%%%
\subsection{Commutative Semirings}

A \emph{commutative semiring} $S$ is a nonempty set endowed with two binary operations, the \emph{addition} $+$ and the \emph{multiplication} $\cdot$, such that the following conditions hold.
\begin{itemize}
  \item $(S,+)$ is a monoid with identity element $0$.
  \smallskip

  \item $(S,\cdot)$ is a commutative semigroup with identity element $1$.
  \smallskip

  \item $a \cdot (b+c) = a \cdot b + a \cdot c$ for all $a,b,c \in S$.
\end{itemize}
Let $S$ be a commutative semiring. We call $(S,+)$ the \emph{additive monoid} of $S$, and for $a,b \in S$ we often write $ab$ instead of $a \cdot b$. Although a more general definition of a semiring does not assume that the multiplication is commutative, in the scope of this paper we tacitly assume that every semiring we deal with is commutative. A subset $S'$ of $S$ is called a \emph{subsemiring} of $S$ if $(S',+)$ is a submonoid of $(S,+)$ that contains $1$ and is closed under multiplication.

\begin{definition}
  A \emph{semidomain} is a subsemiring of an integral domain.
\end{definition}

\noindent Let $S$ be a semidomain. The set $S \setminus \{0\}$ is a monoid under multiplication, which we call the \emph{multiplicative monoid} of $S$ and denote by $S^*$. Following usual conventions from ring theory, we refer to the invertible elements of $S^*$ as \emph{units}, and we let $S^\times$ denote the group of units of $S^*$, which we call the \emph{group of units} of $S$. For $a,b \in S^*$ such that $a$ divides $b$ in $S^*$, we write $a \mid_S b$ instead of $a \mid_{S^*} b$. In a similar manner, for a nonempty subset $X$ of $S^*$, we write $\gcd_S(X)$ instead of $\gcd_{S^*}(X)$.
\smallskip

We let $\mathcal{A}(S)$ denote the set of atoms of the multiplicative monoid $S^*$, and we call the elements of $\mathcal{A}(S)$ \emph{irreducibles} or \emph{multiplicative irreducibles} of $S$. On the other hand, we let $\mathcal{A}_{+}(S)$ denote the set of atoms of the additive monoid of $S$, and we call the elements of $\mathcal{A}_{+}(S)$ \emph{additive atoms} of $S$. The semidomain $S$ is called \emph{additively reduced} (resp., \emph{additively atomic}, \emph{additively Furstenberg}, \emph{additively antimatter}) if its additive monoid is reduced (resp., atomic, Furstenberg, antimatter). An \emph{additively reduced semifield} is an additively reduced semidomain whose nonzero elements are all units. For instance, the semidomain $\qq_{\ge 0}$ of nonnegative rational numbers is an additively reduced semifield.
\smallskip

In an additively reduced semidomain, a finite sum of elements is nonzero provided that at least one of its summands is nonzero.

\medskip
%%%%%%%%%%%%%%%%%%%%%%%%%%%%
\subsection{Laurent Polynomials and Laurent Series}

Let $R$ be an integral domain containing $S$ as a subsemiring. The subsemiring of $R[x]$ consisting of all polynomials with coefficients in $S$ is called the \emph{polynomial semiring} of $S$ and is denoted by $S[x]$, and it is clear that $S[x]$ is a semidomain.
\smallskip

In a similar manner, the \emph{semiring of Laurent polynomials} $S[x^{\pm 1}]$ is the subsemiring of $R[x^{\pm 1}]$ consisting of all Laurent polynomials with coefficients in $S$, while the \emph{semiring of Laurent series} $S \ldb x^{\pm 1} \rdb$ is the subsemiring of $R \ldb x^{\pm 1} \rdb$ consisting of all Laurent series with coefficients in $S$. Throughout this paper, we tacitly assume that every Laurent series has only finitely many terms with negative exponents. Both $S[x^{\pm 1}]$ and $S \ldb x^{\pm 1} \rdb$ are semidomains, and $S[x^{\pm 1}]$ is a subsemiring of $S \ldb x^{\pm 1} \rdb$.
\smallskip

For a Laurent series $f = \sum_{i \in \zz} c_ix^i \in S \ldb x^{\pm 1} \rdb$, we call the set
\[
  \supp \, f := \{i \in \zz : c_i \neq 0\}
\]
the \emph{support} of $f$. We say that $f$ is a \emph{monomial} (resp., a \emph{binomial}, a \emph{trinomial}) if $\supp \, f$ has exactly one element (resp., two elements, three elements). Whenever we write a Laurent polynomial as $\sum_{i=0}^n c_ix^{k_i} \in S[x^{\pm 1}]$, we tacitly assume, unless we specify otherwise, that $k_0 > \dots > k_n$ and $c_0, \dots, c_n \in S^*$. Similarly, whenever we write a Laurent series as $\sum_{i=0}^\infty c_ix^{k_i} \in S \ldb x^{\pm 1} \rdb$, we tacitly assume that $k_i < k_{i+1}$ for every $i \in \nn_0$. In addition, whenever we write an element as the sum of two elements $g$ and $h$ that we claim to be irreducible, we write $[g] + [h]$ instead of $g + h$. For the rest of this section, we assume that $S$ is additively reduced. The proof of the following lemma is routine, and so we omit it.

\begin{lemma} \label{lem:supports}
  Let $S$ be an additively reduced semidomain, and let $M := \{sx^k : s \in S^* \text{ and } k \in \zz\}$ be the submonoid of $S \ldb x^{\pm 1} \rdb^*$ consisting of all nonzero monomials. Then the following statements hold.
  \begin{enumerate}
    \item The equality $\supp \, gh = \supp \, g + \supp \, h$ holds for all $g,h \in S \ldb x^{\pm 1} \rdb^*$.
    \smallskip

    \item Both $S[x^{\pm 1}]^*$ and $M$ are divisor-closed submonoids of $S \ldb x^{\pm 1} \rdb^*$. In particular, a Laurent series is a unit of $S \ldb x^{\pm 1} \rdb$ if and only if it has the form $ux^k$ for some $u \in S^\times$ and $k \in \zz$.
    \smallskip

    \item $sx^k \in \mathcal{A}(S \ldb x^{\pm 1} \rdb)$ if and only if $s \in \mathcal{A}(S)$ for all $s \in S^*$ and $k \in \zz$.
  \end{enumerate}
\end{lemma}

\noindent It follows from part~(2) of Lemma~\ref{lem:supports} that
\[
  S \ldb x^{\pm 1} \rdb^\times = S[x^{\pm 1}]^\times = \{ux^k : u \in S^\times \text{ and } k \in \zz\}.
\]
Since $S[x^{\pm 1}]^*$ is a divisor-closed submonoid of $S \ldb x^{\pm 1} \rdb^*$, we see that $\mathcal{A}(S[x^{\pm 1}]) = \mathcal{A}(S \ldb x^{\pm 1} \rdb) \cap S[x^{\pm 1}]$, and we simply call the elements of this set \emph{irreducible}. In addition, because $S$ is additively reduced, the inclusion $\supp \, g \cup \supp \, h \subseteq \supp(g+h)$ holds for all $g,h \in S \ldb x^{\pm 1} \rdb$. In particular, if a Laurent polynomial (resp., an element of $S$) is the sum of two Laurent series, then both summands are Laurent polynomials (resp., elements of $S$).

\bigskip
%%%%%%%%%%%%%%%%%%%%%%%%%%%%%%%%%%%%%%%%
%%%%%%%%%%%%%%%%%%%%%%%%%%%%%%%%%%%%%%%%
\section{The Goldbach and Strong Goldbach Properties}
\label{sec:Goldbach properties}

In this section, we introduce two Goldbach-type properties, and then we exhibit examples showing that they are not equivalent. When $S$ is additively reduced, parts~(2) and~(3) of Lemma~\ref{lem:supports}, along with the observation following it, ensure that an element of $S$ (resp., of $S[x^{\pm 1}]$) is the sum of two irreducibles of $S$ (resp., of $S[x^{\pm 1}]$) if and only if it is the sum of two irreducibles of $S \ldb x^{\pm 1} \rdb$, and so if $S \ldb x^{\pm 1} \rdb$ satisfies one of the properties introduced in this section, then so do $S[x^{\pm 1}]$ and $S$.

\begin{definition} \label{def:Goldbach property}
  Let $S$ be an additively reduced semidomain. We say that $S$ satisfies the \emph{Goldbach property} if $2s$ is the sum of two multiplicative irreducibles for every nonzero nonunit $s \in S$.
\end{definition}

\noindent The binary Goldbach conjecture holds if and only if $\nn_0$ satisfies the Goldbach property. Every additively reduced semifield satisfies the Goldbach property because it contains no nonzero nonunits, while $\qq_{\ge 0}[x^{\pm 1}]$, which is not a semifield, also satisfies the Goldbach property by Corollary~\ref{cor:semifields} (see also~\cite[Example~3.9]{KP25}). On the other hand, the Goldbach property does not hold in the semidomain $\{0\} \cup \qq_{\ge 1}$, which contains nonzero nonunits but no irreducibles. The following example shows that the Goldbach property may not hold even in the presence of irreducibles.

\begin{example} \label{ex:not Goldbach}
  Let $a,b \in \nn$ be such that $\gcd(a,b) = 1$ and $2 \le a < b$, and consider the semidomain $S := \nn_0[\frac{a}{b}]$. As $S$ is a subsemiring of $\rr_{\ge 0}$, it is additively reduced, and one can readily verify that $S^\times = \{1\}$ (see~\cite{fG18,GG18} for the arithmetic of the additive monoid of $S$). In addition, it follows from~\cite[Corollary~3.4]{DGZ26} that every element of $\zz[\frac{1}{b}]$ that is at least $\frac{b(a-1)}{b-a}$ belongs to $S$. Let us argue that every irreducible of $S$ is less than
  \[
    N := \frac{b^2(a-1)}{b-a}.
  \]
  To do so, take $s \in S$ with $s \ge N$. As $S \subseteq \zz[\frac{1}{b}]$, the element $\frac{s}{b}$ belongs to $\zz[\frac{1}{b}]$ and satisfies $\frac{s}{b} \ge \frac{N}{b} = \frac{b(a-1)}{b-a}$, whence $\frac{s}{b} \in S$. Because $a \ge 2$, the inequality $\frac{b(a-1)}{b-a} > 1$ holds, and so both $b$ and $\frac{s}{b}$ are nonunits of $S$. Thus, the equality $s = b \cdot \frac{s}{b}$ shows that $s$ is not irreducible. As a consequence, the sum of any two irreducibles of $S$ is less than $2N$.

  Now take $n \in \nn$ with $n \ge N$. As $N > 1$ and $S^\times = \{1\}$, $n$ is a nonzero nonunit of $S$. However, $2n \ge 2N$ is not the sum of two irreducibles of $S$. Hence $S$ does not satisfy the Goldbach property. \hfill $\blacksquare$
\end{example}

In semidomains of Laurent polynomials and Laurent series, many nonzero nonunits that are not of the form $2s$ can also be written as sums of two multiplicative irreducibles. Motivated by this observation, we introduce the following stronger version of the Goldbach property.

\begin{definition} \label{def:strong Goldbach property}
  Let $S$ be an additively reduced semidomain. We say that $S$ satisfies the \emph{strong Goldbach property} if every nonzero nonunit of $S$ is the sum of two multiplicative irreducibles.
\end{definition}

\noindent It is clear that the strong Goldbach property implies the Goldbach property. As the following example illustrates, the converse does not hold.

\begin{example} \label{ex:Goldbach but not strong Goldbach}
  Let $S$ be the semidomain consisting of all nonnegative rational numbers whose denominators are odd. One can readily verify that
  \[
    S^\times = \Big\{ \frac{2n+1}{2m+1} : m,n \in \nn_0 \Big\},
  \]
  and also that the irreducibles of $S$ are precisely the associates of $2$. As $1$ is not the sum of two units of $S$, the nonzero nonunit $2$ is not the sum of two irreducibles of $S$, and so $S$ does not satisfy the strong Goldbach property. On the other hand, let us argue that $S$ satisfies the Goldbach property. To do so, take a nonzero nonunit $s \in S$. As $s \notin S^\times$, we can write $s = 2^tu$ for some $t \in \nn$ and $u \in S^\times$. Then
  \[
    2s = 2^{t+1}u = \big[2(2^t - 1)u\big] + [2u],
  \]
  and both summands are irreducible as $u, (2^t - 1)u \in S^\times$. Hence $S$ satisfies the Goldbach property. \hfill $\blacksquare$
\end{example}

\bigskip
%%%%%%%%%%%%%%%%%%%%%%%%%%%%%%%%%%%%%%%%%%%%%%%%%%%%%%%%%%%%%%%%%%%%%%%%%%%%
%%%%%%%%%%%%%%%%%%%%%%%%%%%%%%%%%%%%%%%%%%%%%%%%%%%%%%%%%%%%%%%%%%%%%%%%%%%%
\section{Laurent Series with Coefficients in Additively Furstenberg Semidomains}
\label{sec:Laurent series}

In this section, we study decompositions of Laurent series as sums of multiplicative irreducibles. Kaplan and Polo~\cite[Theorem~4.4]{KP25} proved that, for every additively reduced and additively atomic semidomain $S$ satisfying $\mathcal{A}_{+}(S) = S^\times$, each nonzero Laurent series in $S \ldb x^{\pm 1} \rdb$ that is not a monomial is the sum of at most three multiplicative irreducibles. They also observed that many Laurent series whose supports have a simple structure, such as $\sum_{i=0}^\infty x^i \in \nn_0 \ldb x^{\pm 1} \rdb$, are sums of two irreducibles~\cite[Example~4.6]{KP25}, and this observation motivated~\cite[Conjecture~4.7]{KP25}. As the main result of this section, we reduce the bound from three to two under the weaker assumption that $S$ is additively Furstenberg (Theorem~\ref{thm:Goldbach for Laurent series}), which gives a positive answer to~\cite[Conjecture~4.7]{KP25}.
\smallskip

Throughout this section, $S$ denotes an additively reduced semidomain. Following~\cite{CP23}, we say that a nonzero Laurent series $f \in S \ldb x^{\pm 1} \rdb$ is \emph{monolithic} if for every factorization $f = gh$ in $S \ldb x^{\pm 1} \rdb$, either $g$ or $h$ is a monomial. We will prove that certain Laurent series are irreducible by first showing that they are monolithic and then checking that their coefficients do not have nonunit common divisors. The following lemma, which is the Laurent series version of~\cite[Lemma~3.1]{KP25}, justifies this approach.

\begin{lemma}[{\cite[Lemma~4.1]{KP25}}] \label{lem:irreducibility criterion}
  Let $S$ be an additively reduced semidomain, and let $f \in S \ldb x^{\pm 1} \rdb$ be such that $|\supp \, f| \ge 2$. Then $f$ is irreducible if and only if $f$ is monolithic and every common divisor in $S$ of the coefficients of $f$ is a unit.
\end{lemma}

In the following lemma, we give a necessary condition for a binomial or a trinomial not to be monolithic. For trinomials, the corresponding argument can be found in the proof of~\cite[Lemma~3.5]{KP25}.

\begin{lemma} \label{lem:trinomials}
  Let $S$ be an additively reduced semidomain, and let $f \in S \ldb x^{\pm 1} \rdb$ be either a binomial or a trinomial. If $f$ is not monolithic, then $f = c_0x^{k_0} + c_1x^{k_1} + c_2x^{k_2}$ is a trinomial with $k_0 > k_1 > k_2$ such that $k_0 - k_1 = k_1 - k_2$ and $c_1$ is the sum of two nonzero elements of $S$. In particular, every binomial of $S \ldb x^{\pm 1} \rdb$ is monolithic, and a trinomial $c_0x^{k_0} + c_1x^{k_1} + c_2x^{k_2}$ with $k_0 > k_1 > k_2$ is monolithic provided that either $k_0 - k_2$ is odd or $c_1 \in \mathcal{A}_{+}(S)$.
\end{lemma}

\begin{proof}
  Suppose that $f$ is not monolithic, and write $f = gh$ for some $g,h \in S \ldb x^{\pm 1} \rdb$ such that neither $g$ nor $h$ is a monomial. It follows from part~(1) of Lemma~\ref{lem:supports} that $\supp \, g + \supp \, h = \supp \, f$, which implies that both $\supp \, g$ and $\supp \, h$ are finite. This, along with the fact that the inequality $|X + Y| \ge |X| + |Y| - 1$ holds for any nonempty finite subsets $X$ and $Y$ of $\zz$, ensures that
  \[
    3 \ge |\supp \, f| \ge |\supp \, g| + |\supp \, h| - 1 \ge 3,
  \]
  which implies that $f$ must be a trinomial while both $g$ and $h$ must be binomials. Now write $\supp \, g = \{k, k+n\}$ and $\supp \, h = \{k', k'+n'\}$ for some $k,k' \in \zz$ and $n,n' \in \nn$. Since the set
  \[
    \supp \, f = \supp \, g + \supp \, h = \{k+k', \, k+k'+n, \, k+k'+n', \, k+k'+n+n'\}
  \]
  has exactly three elements, the equality $n = n'$ must hold, in which case the elements of $\supp \, f$ form an arithmetic progression with common difference $n$, whence $k_0 - k_1 = k_1 - k_2 = n$. In addition, if $a$ and $a'$ are the coefficients of $g$ at $k$ and $k+n$, respectively, while $b$ and $b'$ are the coefficients of $h$ at $k'$ and $k'+n$, respectively, then we see that $c_1 = ab' + a'b$, where both $ab'$ and $a'b$ belong to $S^*$. Finally, the last statement of the lemma follows immediately as $k_0 - k_2 = 2n$.
\end{proof}

Lemmas~\ref{lem:irreducibility criterion} and~\ref{lem:trinomials} immediately yield the following corollary.

\begin{cor} \label{cor:binomials}
  Let $S$ be an additively reduced semidomain, and let $c_0, c_1 \in S^*$ and $k_0, k_1 \in \zz$ with $k_0 \neq k_1$. Then the binomial $c_0x^{k_0} + c_1x^{k_1}$ is irreducible if and only if $1 \in \gcd(c_0, c_1)$.
\end{cor}

The parity of the exponents in the support of a Laurent series allows us to prove that certain Laurent series are monolithic. For $f \in S \ldb x^{\pm 1} \rdb$, we let $f(x^{1/2})$ denote the expression obtained from $f$ by replacing $x^k$ by $x^{k/2}$ for every $k \in \zz$ (we only use this notation when $f(x^{1/2}) \in S \ldb x^{\pm 1} \rdb$).

\begin{lemma} \label{lem:scaling}
  Let $S$ be an additively reduced semidomain, and let $f \in S \ldb x^{\pm 1} \rdb$ be such that $f(x^{1/2})$ also belongs to $S \ldb x^{\pm 1} \rdb$. Then the following statements hold.
  \begin{enumerate}
    \item $f$ is irreducible if and only if $f(x^{1/2})$ is irreducible.
    \smallskip

    \item $f$ is the sum of two irreducibles if and only if $f(x^{1/2})$ is the sum of two irreducibles.
  \end{enumerate}
\end{lemma}

\begin{proof}
  First, observe that, for each $g \in S \ldb x^{\pm 1} \rdb$, the Laurent series $g(x^{1/2})$ belongs to $S \ldb x^{\pm 1} \rdb$ if and only if $\supp \, g \subseteq 2\zz$. In particular, $\supp \, f \subseteq 2\zz$.
  \smallskip

  (1) It follows from part~(2) of Lemma~\ref{lem:supports} that $f$ is a unit if and only if $f(x^{1/2})$ is a unit. Therefore we can assume that $f$ is a nonzero nonunit. Suppose first that $f(x^{1/2})$ is not irreducible, and write $f(x^{1/2}) = gh$ for some nonunits $g,h \in S \ldb x^{\pm 1} \rdb$. After replacing $x$ by $x^2$, we obtain the factorization $f = g(x^2)h(x^2)$, whose factors are both nonunits, whence $f$ is not irreducible.

  For the reverse implication, suppose that $f$ is not irreducible, and write $f = gh$ for some nonunits $g,h \in S \ldb x^{\pm 1} \rdb$. After replacing $g$ by $gx^{-m}$ and $h$ by $hx^m$, where $m := \min \supp \, g$, we can assume that $\min \supp \, g = 0$. In this case, it follows from part~(1) of Lemma~\ref{lem:supports} that $\supp \, h \subseteq \supp \, f$ and also that $\min \supp \, h = \min \supp \, f$, which is even. As a consequence, the set $\supp \, g + \min \supp \, h$ is also contained in $\supp \, f$, which in turn implies that every element of both $\supp \, g$ and $\supp \, h$ is even. Thus, $g(x^{1/2})$ and $h(x^{1/2})$ are nonunits of $S \ldb x^{\pm 1} \rdb$, and the equality $f(x^{1/2}) = g(x^{1/2})h(x^{1/2})$ shows that $f(x^{1/2})$ is not irreducible.
  \smallskip

  (2) Suppose first that $f(x^{1/2}) = g+h$ for some irreducibles $g,h \in S \ldb x^{\pm 1} \rdb$. In this case, $f = [g(x^2)] + [h(x^2)]$, and after applying part~(1) to $g(x^2)$ and $h(x^2)$, we see that both summands are irreducible. Conversely, suppose that $f = g+h$ for some irreducibles $g,h \in S \ldb x^{\pm 1} \rdb$. As $S$ is additively reduced, $\supp \, g \cup \supp \, h \subseteq \supp \, f \subseteq 2\zz$, which means that both $g(x^{1/2})$ and $h(x^{1/2})$ belong to $S \ldb x^{\pm 1} \rdb$. Hence $f(x^{1/2}) = [g(x^{1/2})] + [h(x^{1/2})]$, where both summands are irreducible by part~(1).
\end{proof}

Now let $f \in S \ldb x^{\pm 1} \rdb$ be a Laurent series that is not a monomial such that $\min \supp \, f = 0$. As $\supp \, f$ contains a positive integer, there exists a largest $d \in \nn_0$ such that $2^d$ divides every element of $\supp \, f$. Let $f_d$ be the Laurent series obtained from $f$ after replacing $x^k$ by $x^{k/2^d}$ for every $k \in \zz$, and observe that $f_d$ belongs to $S \ldb x^{\pm 1} \rdb$ and that $\supp \, f_d$ contains an odd integer. Therefore, after applying part~(2) of Lemma~\ref{lem:scaling} repeatedly, we can assume that $\supp \, f$ contains an odd integer whenever our purpose is to write $f$ as the sum of two irreducibles.

\begin{lemma} \label{lem:monolithic parity}
  Let $S$ be an additively reduced semidomain, and let $f \in S \ldb x^{\pm 1} \rdb$ be such that $\min \supp \, f = 0$. Then the following statements hold.
  \begin{enumerate}
    \item If $\supp \, f$ contains only one odd integer and $|\supp \, f| > 3$, then $f$ is monolithic.
    \smallskip

    \item If $\supp \, f$ contains no positive even integers, then $f$ is monolithic.
  \end{enumerate}
\end{lemma}

\begin{proof}
  (1) Suppose, towards a contradiction, that $f = gh$ for some $g,h \in S \ldb x^{\pm 1} \rdb$ such that neither $g$ nor $h$ is a monomial. After multiplying $g$ and $h$ by suitable monomial units, we can assume that $\min \supp \, g = \min \supp \, h = 0$, in which case part~(1) of Lemma~\ref{lem:supports} guarantees that both $\supp \, g$ and $\supp \, h$ are contained in $\supp \, f$. Now let $2k+1$ be the only odd integer in $\supp \, f$, which is then the only odd integer that can belong to either $\supp \, g$ or $\supp \, h$. As $2k+1$ is the sum of an element of $\supp \, g$ and an element of $\supp \, h$, one of these two elements must be odd, and so we can assume, without loss of generality, that $2k+1 \in \supp \, h$. Observe that $\supp \, g$ cannot contain a positive even integer $2m$ as, otherwise, $2m + 2k + 1$ would be an odd integer in $\supp \, f$ greater than $2k+1$. This, along with the fact that $g$ is not a monomial, ensures that $\supp \, g$ contains a positive odd integer, which must be $2k+1$. Therefore $\supp \, g = \{0, 2k+1\}$. Since $2k+1$ also belongs to $\supp \, g$, we can now apply the same argument to the pair $(h,g)$ instead of the pair $(g,h)$ to obtain that $\supp \, h = \{0, 2k+1\}$. However, this implies that $\supp \, f = \{0, 2k+1, 4k+2\}$, which contradicts that $|\supp \, f| > 3$.
  \smallskip

  (2) Suppose, towards a contradiction, that $f = gh$ for some $g,h \in S \ldb x^{\pm 1} \rdb$ such that neither $g$ nor $h$ is a monomial. As in the proof of part~(1), we can assume that $\min \supp \, g = \min \supp \, h = 0$, in which case both $\supp \, g$ and $\supp \, h$ are contained in $\supp \, f$. Since neither $g$ nor $h$ is a monomial, we can take positive integers $i \in \supp \, g$ and $j \in \supp \, h$, which must be odd because they belong to $\supp \, f$. However, it follows from part~(1) of Lemma~\ref{lem:supports} that $i+j$ belongs to $\supp \, f$, which is not possible because $i+j$ is a positive even integer.
\end{proof}

We are in a position to establish the main result of this section.

\begin{theorem} \label{thm:Goldbach for Laurent series}
  Let $S$ be an additively reduced and additively Furstenberg semidomain. Then the following conditions are equivalent.
  \begin{enumerate}
    \item[(a)] $\mathcal{A}_{+}(S) \subseteq S^\times$.
    \smallskip

    \item[(b)] Every nonzero $f \in S \ldb x^{\pm 1} \rdb$ (resp., $f \in S[x^{\pm 1}]$) that is not a monomial can be written as the sum of at most two multiplicative irreducibles.
    \smallskip

    \item[(c)] There exists $m \in \nn_{\ge 2}$ such that every nonzero $f \in S \ldb x^{\pm 1} \rdb$ (resp., $f \in S[x^{\pm 1}]$) that is not a monomial can be written as the sum of at most $m$ multiplicative irreducibles.
  \end{enumerate}
  Moreover, if these conditions hold, then $\mathcal{A}_{+}(S) = S^\times$, and every nonzero $f \in S \ldb x^{\pm 1} \rdb$ (resp., $f \in S[x^{\pm 1}]$) that is not a monomial is the sum of exactly two irreducibles unless one of the following holds.
  \begin{enumerate}
    \item $f = c_0x^{k_0} + c_1x^{k_1}$, where $c_0, c_1 \in S^*$ and $k_0, k_1 \in \zz$ satisfy $k_0 > k_1$ and $\{c_0, c_1\} \cap S^\times \neq \emptyset$.
    \smallskip

    \item $f = c_0x^{k_0} + c_1x^{k_1} + c_2x^{k_2}$, where $c_0, c_1, c_2 \in S^\times$ and $k_0, k_1, k_2 \in \zz$ satisfy $k_0 > k_1 > k_2$.
  \end{enumerate}
\end{theorem}

\begin{proof}
  In light of the discussion right after Lemma~\ref{lem:supports}, it suffices to prove the statements for $S \ldb x^{\pm 1} \rdb$ (the Laurent series we use to prove the implication (c) $\Rightarrow$ (a) is a polynomial).
  \smallskip

  (b) $\Rightarrow$ (c): This is clear.
  \smallskip

  (c) $\Rightarrow$ (a): Let $m$ be as in condition~(c), and suppose, by way of contradiction, that there exists $a \in \mathcal{A}_{+}(S) \setminus S^\times$. Now consider the polynomial $f := \sum_{i=0}^m ax^i$, and write $f = g_1 + \dots + g_r$ for some irreducibles $g_1, \dots, g_r \in S \ldb x^{\pm 1} \rdb$ with $r \le m$. As $S$ is additively reduced, $\supp \, g_j \subseteq \supp \, f$ for every $j \in \ldb 1,r \rdb$. For each $i \in \ldb 0,m \rdb$, exactly one of the coefficients of $g_1, \dots, g_r$ at $i$ is nonzero because their sum is the additive atom $a$. Thus, $g_j = a\sum_{i \in \supp \, g_j} x^i$ for every $j \in \ldb 1,r \rdb$, and so each $g_j$ is a monomial as $a \notin S^\times$. Hence $r \ge m+1$, a contradiction.
  \smallskip

  (a) $\Rightarrow$ (b): Let us first argue that the equality $\mathcal{A}_{+}(S) = S^\times$ holds. Suppose that some $u \in S^\times$ can be written as $u = a+b$ for some $a,b \in S^*$. Then every $s \in S^*$ can be written as $s = su^{-1}a + su^{-1}b$, where both summands are nonzero, which implies that $\mathcal{A}_{+}(S)$ is empty, contradicting that $S$ is additively Furstenberg. Thus, $S^\times \subseteq \mathcal{A}_{+}(S)$, and the reverse inclusion is condition~(a). Now the fact that $S$ is additively Furstenberg allows us to write each $s \in S^*$ as $s = u_s + v_s$, where $u_s \in S^\times$ and $v_s \in S$, in which case $v_s = 0$ if and only if $s \in S^\times$ (for the coefficients of a Laurent series, we simplify this notation by writing $c_i = u_i + v_i$ instead of $c_i = u_{c_i} + v_{c_i}$). In addition, it follows from Lemmas~\ref{lem:irreducibility criterion} and~\ref{lem:trinomials}, along with Corollary~\ref{cor:binomials}, that the equality $\mathcal{A}_{+}(S) = S^\times$ guarantees that every Laurent series satisfying one of the following conditions is irreducible.
  \begin{enumerate}
    \item[(i)] It is a binomial having at least one unit coefficient.
    \smallskip

    \item[(ii)] It is a trinomial $d_0x^{m_0} + d_1x^{m_1} + d_2x^{m_2}$ with $m_0 > m_1 > m_2$ such that $d_1 \in S^\times$.
  \end{enumerate}
  Now fix a nonzero $f \in S \ldb x^{\pm 1} \rdb$ that is not a monomial. We split the rest of the proof into the following three cases, and we should emphasize that our arguments in the first two cases are similar to those given in the proofs of~\cite[Lemmas~3.4 and~3.5]{KP25}.
  \smallskip

  \noindent \textsc{Case 1:} $|\supp \, f| = 2$. After multiplying $f$ by a suitable monomial unit, we can write $f = c_1x^{k_1} + c_0$ for some $k_1 \in \nn$ and $c_0, c_1 \in S^*$. If either $c_0$ or $c_1$ is a unit, then $f$ is irreducible by Corollary~\ref{cor:binomials}. Otherwise, both $v_0$ and $v_1$ are nonzero, and so
  \[
    f = \left[u_1x^{k_1} + v_0\right] + \left[v_1x^{k_1} + u_0\right]
  \]
  is the sum of two binomials of type~(i), both of which are irreducible.
  \smallskip

  \noindent \textsc{Case 2:} $|\supp \, f| \in \{3,4\}$. Let us first consider the case where $f$ is a trinomial. After multiplying $f$ by a suitable monomial unit, we can write $f = c_2x^{k_2} + c_1x^{k_1} + c_0$ for some $k_1, k_2 \in \nn$ with $k_2 > k_1$ and some $c_0, c_1, c_2 \in S^*$, and it is convenient to set $k_0 := 0$. Observe that if $c_j = u + u'$ for some $j \in \{0,1,2\}$ and $u, u' \in S^\times$, then
  \[
    f = \left[ux^{k_j} + c_ix^{k_i}\right] + \left[u'x^{k_j} + c_\ell x^{k_\ell}\right],
  \]
  where $\{i,j,\ell\} = \{0,1,2\}$ and both summands are binomials of type~(i). Hence we can assume that none of the coefficients $c_0$, $c_1$, and $c_2$ is the sum of two units.

  Assume first that $c_1 \in S^\times$, in which case $f$ is a trinomial of type~(ii) and, therefore, it is irreducible. If, in addition, $c_0 \notin S^\times$, then $v_0 \neq 0$, which allows us to write
  \[
    f = \left[c_2x^{k_2} + u_0\right] + \left[c_1x^{k_1} + v_0\right].
  \]
  Similarly, if $c_2 \notin S^\times$, then $v_2 \neq 0$, and so we can write
  \[
    f = \left[u_2x^{k_2} + c_0\right] + \left[v_2x^{k_2} + c_1x^{k_1}\right].
  \]
  In both decompositions, each summand is a binomial of type~(i) and is, therefore, irreducible. Now assume that $c_1 \notin S^\times$, which means that $v_1 \neq 0$. In this case,
  \[
    f = \left[u_2x^{k_2} + v_1x^{k_1}\right] + \left[v_2x^{k_2} + u_1x^{k_1} + c_0\right],
  \]
  where the first summand is a binomial of type~(i) while the second one is either a binomial of type~(i) or a trinomial of type~(ii), depending on whether $v_2 = 0$. Hence both are irreducible.

  Suppose now that $|\supp \, f| = 4$. After multiplying $f$ by a suitable monomial unit, we can write $f = c_3x^{k_3} + c_2x^{k_2} + c_1x^{k_1} + c_0$ for some $k_1, k_2, k_3 \in \nn$ with $k_3 > k_2 > k_1$ and $c_0, \dots, c_3 \in S^*$. Then
  \[
    f = \left[c_3x^{k_3} + u_2x^{k_2} + v_1x^{k_1}\right] + \left[v_2x^{k_2} + u_1x^{k_1} + c_0\right],
  \]
  where both summands are irreducible as each of them is of type~(i) or type~(ii).
  \smallskip

  \noindent \textsc{Case 3:} $|\supp \, f| \ge 5$. After multiplying $f$ by a suitable monomial unit, we can write $f = \sum_{i=0}^\infty c_ix^i$, where $c_i \in S$ for every $i \in \nn_0$ and $c_0 \in S^*$. In light of part~(2) of Lemma~\ref{lem:scaling} and the discussion following it, we can further assume that $\supp \, f$ contains an odd integer, and we let $2k+1$ be the smallest odd integer in $\supp \, f$. As before, for each $i \in \supp \, f$ we write $c_i = u_i + v_i$, where $u_i \in S^\times$ and $v_i \in S$. It follows from Lemma~\ref{lem:irreducibility criterion} that a Laurent series that is not a monomial and has a unit coefficient is irreducible as soon as it is monolithic. Therefore, in each of Cases~3.1, 3.2, and~3.3 below, it suffices to write $f$ as the sum of two Laurent series, each having a unit coefficient, and then to argue that both of them are monolithic (recall that every binomial is monolithic by Lemma~\ref{lem:trinomials}).
  \smallskip

  \noindent \textsc{Case 3.1:} $\supp \, f$ contains no positive even integers. Suppose first that $c_0 \notin S^\times$, and set
  \[
    g := v_0 + u_{2k+1}x^{2k+1} \quad \text{ and } \quad h := u_0 + v_{2k+1}x^{2k+1} + \sum_{i=k+1}^\infty c_{2i+1}x^{2i+1}.
  \]
  Then $f = g+h$, and $g$ is a binomial because $v_0 \neq 0$. On the other hand, the support of $h$ contains $0$, at least three odd integers, and no positive even integers. Therefore $h$ is not a monomial and, by part~(2) of Lemma~\ref{lem:monolithic parity}, it is monolithic. Note also that $u_{2k+1}$ and $u_0$ are unit coefficients of $g$ and $h$, respectively. Suppose now that $c_0 \in S^\times$. As $|\supp \, f| \ge 5$, we can take two distinct nonzero exponents $k', k'' \in \supp \, f$ and set $h := u_{k'}x^{k'} + u_{k''}x^{k''}$ and $g := f - h$, so that $h$ is a binomial whose coefficients are units. In addition, $\supp \, g$ contains $0$ but no positive even integers, and $|\supp \, g| \ge |\supp \, f| - 2 \ge 3$, whence $g$ is not a monomial and, by part~(2) of Lemma~\ref{lem:monolithic parity}, it is monolithic. Since $c_0$ is a unit coefficient of $g$, we are done.
  \smallskip

  \noindent \textsc{Case 3.2:} $2k+1$ is the only odd integer in $\supp \, f$. As $|\supp \, f| \ge 5$, the set $\supp \, f$ contains at least $4$ even integers and, therefore, at least $3$ positive even integers. Suppose first that neither $c_0$ nor $c_{2k+1}$ is a unit, and consider the Laurent series
  \[
    g := v_0 + u_{2k+1}x^{2k+1} + \sum_{i=1}^\infty c_{2i}x^{2i} \quad \text{ and } \quad h := u_0 + v_{2k+1}x^{2k+1}.
  \]
  Then $f = g+h$, and $h$ is a binomial with unit coefficient $u_0$. In addition, $\supp \, g = \supp \, f$ because $v_0 \neq 0$, whence $g$ is monolithic by part~(1) of Lemma~\ref{lem:monolithic parity}, while $u_{2k+1}$ is a unit coefficient of $g$.

  Suppose now that $c_{2k+1} \in S^\times$. In this case, we take two distinct positive even integers $2m$ and $2m'$ in $\supp \, f$, and we set $h := u_{2m}x^{2m} + u_{2m'}x^{2m'}$ and $g := f - h$. Then $\supp \, g$ contains both $0$ and $2k+1$, and $|\supp \, g| \ge |\supp \, f| - 2 \ge 3$. If $|\supp \, g| > 3$, then $g$ is monolithic by part~(1) of Lemma~\ref{lem:monolithic parity}. Otherwise, $\supp \, g = \{0, 2k+1, 2m''\}$ for some $m'' \in \nn$, and either the difference between the largest and the smallest elements of $\supp \, g$ is the odd integer $2k+1$ (when $2m'' < 2k+1$) or $2k+1$ is the second largest element of $\supp \, g$ and the coefficient of $g$ at $2k+1$ is $c_{2k+1} \in S^\times = \mathcal{A}_{+}(S)$ (when $2m'' > 2k+1$). In both cases, $g$ is monolithic by Lemma~\ref{lem:trinomials}.

  Finally, suppose that $c_0 \in S^\times$ but $c_{2k+1} \notin S^\times$. Take a positive even integer $2m \in \supp \, f$, and set $h := u_{2k+1}x^{2k+1} + u_{2m}x^{2m}$ and $g := f - h$. Then $h$ is a binomial, and the fact that $v_{2k+1} \neq 0$ ensures that $2k+1 \in \supp \, g$. Thus, $\supp \, g$ contains $0$, and $2k+1$ is the only odd integer in $\supp \, g$. This, along with the fact that $|\supp \, g| \ge |\supp \, f| - 1 > 3$, guarantees that $g$ is monolithic by part~(1) of Lemma~\ref{lem:monolithic parity}. In each of the three decompositions above, both summands have a unit coefficient.
  \smallskip

  \noindent \textsc{Case 3.3:} $\supp \, f$ contains at least two odd integers and at least one positive even integer. Set
  \begin{equation} \label{eq:case 3.3}
    g := v_0 + u_{2k+1}x^{2k+1} + \sum_{i=1}^\infty c_{2i}x^{2i} \quad \text{ and } \quad h := u_0 + v_{2k+1}x^{2k+1} + \sum_{i=k+1}^\infty c_{2i+1}x^{2i+1},
  \end{equation}
  so that $f = g+h$. As the support of $h$ contains $0$, at least one odd integer, and no positive even integers, it follows from part~(2) of Lemma~\ref{lem:monolithic parity} that $h$ is monolithic, which implies that $h$ is irreducible because $u_0 \in S^\times$. As the coefficient $u_{2k+1}$ of $g$ is a unit, the irreducibility of $g$ will follow from Lemma~\ref{lem:irreducibility criterion} once we establish the following claim.
  \smallskip

  \noindent \textsc{Claim.} The Laurent series $g$ in~\eqref{eq:case 3.3} is monolithic.
  \smallskip

  \noindent \textsc{Proof of Claim.} Observe that $\supp \, g$ contains $2k+1$ and at least one positive even integer, and also that $0 \in \supp \, g$ if and only if $v_0 \neq 0$. Now set $\ell := \min \supp \, g$ and $g' := gx^{-\ell}$. It suffices to show that $g'$ is monolithic. Suppose first that $v_0 = 0$ and $\ell = 2k+1$. In this case, every element of $\supp \, g \setminus \{2k+1\}$ is even, which means that every element of $\supp \, g' \setminus \{0\}$ is odd. As a result, $g'$ is monolithic by part~(2) of Lemma~\ref{lem:monolithic parity}. Otherwise, $\ell$ is even (indeed, $\ell = 0$ when $v_0 \neq 0$), in which case each element of $\supp \, g'$ has the same parity as the corresponding element of $\supp \, g$. Hence $\supp \, g'$ contains $0$, and $2k+1-\ell$ is the only odd integer in $\supp \, g'$. If $|\supp \, g'| > 3$ (resp., $|\supp \, g'| = 2$), then $g'$ is monolithic by part~(1) of Lemma~\ref{lem:monolithic parity} (resp., by Lemma~\ref{lem:trinomials}). Therefore we can assume that $g'$ is a trinomial, and write $\supp \, g' = \{0, 2k+1-\ell, 2m\}$ for some $m \in \nn$. In this case, either the difference between the largest and the smallest elements of $\supp \, g'$ is the odd integer $2k+1-\ell$ (when $2m < 2k+1-\ell$) or $2k+1-\ell$ is the second largest element of $\supp \, g'$ and the coefficient of $g'$ at $2k+1-\ell$ is $u_{2k+1} \in S^\times = \mathcal{A}_{+}(S)$ (when $2m > 2k+1-\ell$). In both cases, $g'$ is monolithic by Lemma~\ref{lem:trinomials}, and so the claim is established.
  \smallskip

  Hence both $g$ and $h$ are irreducible, which concludes our proof.
\end{proof}

Since every atomic monoid is Furstenberg and the equality $\mathcal{A}_{+}(S) = S^\times$ holds under the conditions of Theorem~\ref{thm:Goldbach for Laurent series}, we see that Theorem~\ref{thm:Goldbach for Laurent series} gives a positive answer to~\cite[Conjecture~4.7]{KP25}. In addition, the version of Theorem~\ref{thm:Goldbach for Laurent series} for Laurent polynomials extends~\cite[Theorem~3.6]{KP25} to the class consisting of all additively Furstenberg semidomains.

\bigskip
%%%%%%%%%%%%%%%%%%%%%%%%%%%%%%%%%%%
%%%%%%%%%%%%%%%%%%%%%%%%%%%%%%%%%%%
\section{Ascent of the Goldbach Property}
\label{sec:ascent}

Let $S$ be an additively reduced semidomain. As observed at the beginning of Section~\ref{sec:Goldbach properties}, if either $S[x^{\pm 1}]$ or $S \ldb x^{\pm 1} \rdb$ satisfies the Goldbach property, then so does $S$. Our main purpose in this section is to study the converse, namely, the ascent of the Goldbach property from $S$ to $S[x^{\pm 1}]$ and to $S \ldb x^{\pm 1} \rdb$.
\smallskip

We first observe that Theorem~\ref{thm:Goldbach for Laurent series} yields the ascent of the Goldbach property to both $S[x^{\pm 1}]$ and $S \ldb x^{\pm 1} \rdb$ when the additive atoms of $S$ are units.

\begin{cor} \label{cor:Goldbach ascent}
  Let $S$ be an additively reduced and additively Furstenberg semidomain such that $\mathcal{A}_{+}(S) \subseteq S^\times$. Then the following conditions are equivalent.
  \begin{enumerate}
    \item[(a)] $S$ satisfies the Goldbach property.
    \smallskip

    \item[(b)] $S[x^{\pm 1}]$ satisfies the Goldbach property.
    \smallskip

    \item[(c)] $S \ldb x^{\pm 1} \rdb$ satisfies the Goldbach property.
  \end{enumerate}
\end{cor}

\begin{proof}
  (b) $\Rightarrow$ (a) and (c) $\Rightarrow$ (a): This follows from the observation at the beginning of this section.
  \smallskip

  (a) $\Rightarrow$ (b) and (a) $\Rightarrow$ (c): First, observe that $\mathcal{A}_{+}(S) = S^\times$ by Theorem~\ref{thm:Goldbach for Laurent series}. Now let $f$ be a nonzero nonunit of $S[x^{\pm 1}]$ (resp., of $S \ldb x^{\pm 1} \rdb$). If $f$ is a monomial, then $f = sx^k$ for some nonzero nonunit $s \in S$ and $k \in \zz$. In this case, we can use that $S$ satisfies the Goldbach property to write $2s = p+q$ for some $p,q \in \mathcal{A}(S)$, and both summands of $2f = [px^k] + [qx^k]$ are irreducible by part~(3) of Lemma~\ref{lem:supports}. Suppose, therefore, that $f$ is not a monomial. Since every coefficient of $2f$ is the sum of two nonzero elements, the equality $S^\times = \mathcal{A}_{+}(S)$ guarantees that no coefficient of $2f$ is a unit. Hence $2f$ is the sum of two irreducibles of $S[x^{\pm 1}]$ (resp., of $S \ldb x^{\pm 1} \rdb$) by Theorem~\ref{thm:Goldbach for Laurent series}.
\end{proof}

\medskip
%%%%%%%%%%%%%%%%%%%%%%%%%%%%%%%%%%%%%%%%%%%%%%
\subsection{Ascent to Semidomains of Laurent Series}

The proofs in Section~\ref{sec:Laurent series} are based on writing each coefficient of a Laurent series as $u+v$ for some $u \in S^\times$ and $v \in S$. We now use decompositions of the form $2s = p+q$ in $S$ to decompose the elements of the form $2f$ in $S \ldb x^{\pm 1} \rdb$, and in order to guarantee that the resulting summands are irreducible, we choose $p$ and $q$ so that they are coprime to certain elements of $S$.

\begin{prop} \label{prop:coprime Goldbach ascent}
  Let $S$ be an additively reduced semidomain, and suppose that, for all $s, s_1, s_2 \in S^*$, there exist $p,q \in S^*$ with $2s = p+q$ satisfying the following conditions.
  \begin{enumerate}
    \item[(i)] $1 \in \gcd(p, s_1)$ and $1 \in \gcd(q, s_2)$.
    \smallskip

    \item[(ii)] Both $p$ and $q$ are irreducible provided that $s$ is a nonunit.
  \end{enumerate}
  Then $S \ldb x^{\pm 1} \rdb$ satisfies the Goldbach property.
\end{prop}

\begin{proof}
  Fix a nonzero nonunit $f \in S \ldb x^{\pm 1} \rdb$, and let us prove that $2f$ is the sum of two irreducibles. After multiplying $f$ by a suitable monomial unit, we can assume that $\min \supp \, f = 0$. We split the rest of the proof into the following three cases.
  \smallskip

  \noindent \textsc{Case 1:} $|\supp \, f| \le 2$. If $f$ is a monomial, then $f = c_0$ for some nonzero nonunit $c_0 \in S$, and condition~(ii) allows us to write $2c_0 = p_0 + q_0$ for some $p_0, q_0 \in \mathcal{A}(S)$, in which case both summands of $2f = [p_0] + [q_0]$ are irreducibles of $S \ldb x^{\pm 1} \rdb$ by part~(3) of Lemma~\ref{lem:supports}. Otherwise, $f = c_0 + c_1x^{k_1}$ for some $c_0, c_1 \in S^*$ and $k_1 \in \nn$. In this case, we first use our hypothesis to write $2c_0 = p_0 + q_0$ for some $p_0, q_0 \in S^*$, and then we use it once again to write $2c_1 = p_1 + q_1$ for some $p_1, q_1 \in S^*$ such that $1 \in \gcd(p_0, p_1)$ and $1 \in \gcd(q_0, q_1)$. Therefore
  \[
    2f = \left[p_0 + p_1x^{k_1}\right] + \left[q_0 + q_1x^{k_1}\right],
  \]
  and Corollary~\ref{cor:binomials} ensures that both summands are irreducible.
  \smallskip

  \noindent \textsc{Case 2:} $|\supp \, f| = 3$. Write $f = c_0 + c_1x^{k_1} + c_2x^{k_2}$ for some $k_1, k_2 \in \nn$ with $k_1 < k_2$ and $c_0, c_1, c_2 \in S^*$. This time, we use our hypothesis to write $2c_0 = p_0 + q_0$ for some $p_0, q_0 \in S^*$ such that $1 \in \gcd(p_0, 2c_1)$ and $1 \in \gcd(q_0, 2c_2)$, which allows us to write
  \[
    2f = \left[p_0 + 2c_1x^{k_1}\right] + \left[q_0 + 2c_2x^{k_2}\right],
  \]
  where both summands are irreducible by Corollary~\ref{cor:binomials}.
  \smallskip

  \noindent \textsc{Case 3:} $|\supp \, f| \ge 4$. Write $f = \sum_{i=0}^\infty c_ix^i$, where $c_i \in S$ for every $i \in \nn_0$ and $c_0 \in S^*$. In light of part~(2) of Lemma~\ref{lem:scaling} and the discussion following it, we can assume that $\supp \, f$ contains an odd integer, and we let $2k+1$ be the smallest odd integer in $\supp \, f$. By Lemma~\ref{lem:irreducibility criterion}, each summand in the decompositions below is irreducible provided that it is monolithic and has two coprime coefficients.
  \smallskip

  \noindent \textsc{Case 3.1:} $\supp \, f$ contains no positive even integers. As $|\supp \, f| \ge 4$, we can take the smallest odd integer $2k'+1$ in $\supp \, f$ that is greater than $2k+1$. By hypothesis, we can now write $2c_0 = p_0 + q_0$ for some $p_0, q_0 \in S^*$ such that $1 \in \gcd(p_0, 2c_{2k+1})$ and $1 \in \gcd(q_0, 2c_{2k'+1})$, and so
  \[
    2f = \left[p_0 + 2c_{2k+1}x^{2k+1}\right] + \left[q_0 + \sum_{i=k+1}^\infty 2c_{2i+1}x^{2i+1}\right].
  \]
  The first summand is irreducible by Corollary~\ref{cor:binomials}. As for the second summand, its support contains $0$ and $2k'+1$ but no positive even integers, and so it is monolithic by part~(2) of Lemma~\ref{lem:monolithic parity}. As its coefficients $q_0$ and $2c_{2k'+1}$ are coprime, the second summand is also irreducible.
  \smallskip

  \noindent \textsc{Case 3.2:} $\supp \, f$ contains exactly one positive even integer, namely, $2m$. Write $2c_0 = p_0 + q_0$ for some $p_0, q_0 \in S^*$ such that $1 \in \gcd(p_0, 2c_{2m})$ and $1 \in \gcd(q_0, 2c_{2k+1})$. Then
  \[
    2f = \left[p_0 + 2c_{2m}x^{2m}\right] + \left[q_0 + \sum_{i=k}^\infty 2c_{2i+1}x^{2i+1}\right].
  \]
  As in Case~3.1, both summands are irreducible, where we now use that $1 \in \gcd(q_0, 2c_{2k+1})$.
  \smallskip

  \noindent \textsc{Case 3.3:} $\supp \, f$ contains at least two positive even integers. We first use our hypothesis to write $2c_0 = p_0 + q_0$ for some $p_0, q_0 \in S^*$, and then we use it once again to write $2c_{2k+1} = p_1 + q_1$ for some $p_1, q_1 \in S^*$ such that $1 \in \gcd(p_0, p_1)$ and $1 \in \gcd(q_0, q_1)$. Then
  \begin{equation} \label{eq:coprime Goldbach two even}
    2f = \left[p_0 + p_1x^{2k+1} + \sum_{i=1}^\infty 2c_{2i}x^{2i}\right] + \left[q_0 + q_1x^{2k+1} + \sum_{i=k+1}^\infty 2c_{2i+1}x^{2i+1}\right].
  \end{equation}
  Observe that the support of the first summand in~\eqref{eq:coprime Goldbach two even} contains $0$ and at least two positive even integers, while $2k+1$ is the only odd integer it contains. Thus, the support of the first summand has at least $4$ elements, whence the first summand is monolithic by part~(1) of Lemma~\ref{lem:monolithic parity}, which in turn implies that it is irreducible because $1 \in \gcd(p_0, p_1)$. On the other hand, the support of the second summand contains $0$ and $2k+1$ but no positive even integers, which implies that the second summand is monolithic by part~(2) of Lemma~\ref{lem:monolithic parity}, and it is irreducible because $1 \in \gcd(q_0, q_1)$.
  \smallskip

  Hence $S \ldb x^{\pm 1} \rdb$ satisfies the Goldbach property, which concludes our proof.
\end{proof}

Let $F$ be an additively reduced semifield. After taking $p = q = s$ in Proposition~\ref{prop:coprime Goldbach ascent}, we see that $F \ldb x^{\pm 1} \rdb$ satisfies the Goldbach property and, as $2 \in F^\times$, the strong Goldbach property. This, along with the discussion at the beginning of Section~\ref{sec:Goldbach properties}, yields the following corollary.

\begin{cor} \label{cor:semifields}
  For each additively reduced semifield $F$, both $F[x^{\pm 1}]$ and $F \ldb x^{\pm 1} \rdb$ satisfy the strong Goldbach property and, therefore, the Goldbach property.
\end{cor}

Kaplan and Polo~\cite[Example~3.9]{KP25} proved that every $f \in \qq_{\ge 0}[x^{\pm 1}]$ that is not a monomial is the sum of two irreducibles, and Corollary~\ref{cor:semifields} extends their result to every additively reduced semifield.
\smallskip

By condition~(ii), every additively reduced semidomain satisfying the hypothesis of Proposition~\ref{prop:coprime Goldbach ascent} satisfies the Goldbach property. As the following example illustrates, this hypothesis holds not only for additively reduced semifields but also for some semidomains that are not semifields.

\begin{example} \label{ex:Laurent subsemiring}
  Let $S$ be the subset of $\zz[x^{\pm 1}]$ consisting of $0$ and all nonzero Laurent polynomials whose coefficients at the minimum of their supports are positive, that is,
  \[
    S := \{0\} \cup \big\{ c_1x^{k_1} + \dots + c_nx^{k_n} \in \zz[x^{\pm 1}] : k_1 > \dots > k_n \text{ and } c_n > 0 \big\}.
  \]
  Clearly, $S$ is an additively reduced subsemiring of $\zz[x^{\pm 1}]$ with $S^\times = \{x^j : j \in \zz\}$. As a consequence, a nonunit $g \in S$ is an irreducible of $S$ provided that, for some choice of sign and some $j \in \zz$, the Laurent polynomial $\pm x^jg$ is a polynomial of $\zz[x]$ with nonzero constant term that is irreducible in $\zz[x]$. In order to verify the irreducibility of such polynomials, we will use Perron's criterion~\cite{oP07}, which states that a monic polynomial $x^d + a_{d-1}x^{d-1} + \dots + a_0 \in \zz[x]$ with $d \ge 2$, $a_0 \neq 0$, and $|a_{d-1}| > 1 + |a_{d-2}| + \dots + |a_0|$ is irreducible in $\zz[x]$.

  Let us first show that $S$ satisfies the strong Goldbach property. To do so, let $f \in S$ be a nonzero nonunit, and write $f = c_1x^{k_1} + \dots + c_nx^{k_n}$ for some $k_1 > \dots > k_n$ and nonzero $c_1, \dots, c_n \in \zz$, so that $c_n \ge 1$. In each of the following cases, we write $f$ as the sum of two elements of $S$ in such a way that, after multiplying each summand by a suitable Laurent polynomial of the form $\pm x^j$, we obtain a polynomial to which Perron's criterion applies, which means that both summands are irreducible.
  \smallskip

  \noindent \textsc{Case 1:} $n = 1$. As $f \notin S^\times$, we see that $c_1 \ge 2$. Now, for each $N \in \nn$ with $N > c_1 + 2$, we can write
  \[
    f = \left[c_1x^{k_1} - x^{k_1+1} - Nx^{k_1+2} - x^{k_1+3}\right] + \left[x^{k_1+1} + Nx^{k_1+2} + x^{k_1+3}\right],
  \]
  and after multiplying the first and the second summands by $-x^{-k_1}$ and $x^{-k_1-1}$, respectively, we obtain the polynomials $x^3 + Nx^2 + x - c_1$ and $x^2 + Nx + 1$.
  \smallskip

  \noindent \textsc{Case 2:} $n \ge 2$ and $c_n \ge 2$. For each $N \in \nn$ with $N > 2$ and $N + c_1 > 1 + \sum_{i=2}^n |c_i|$, we can write
  \[
    f = \left[x^{k_1+1} + (N + c_1)x^{k_1} + \sum_{i=2}^{n-1} c_ix^{k_i} + (c_n - 1)x^{k_n}\right] + \left[-x^{k_1+1} - Nx^{k_1} + x^{k_n}\right],
  \]
  and after setting $d := k_1 - k_n$ and multiplying the first and the second summands by $x^{-k_n}$ and $-x^{-k_n}$, respectively, we obtain the polynomials $x^{d+1} + (N + c_1)x^d + \dots + (c_n - 1)$, whose constant term $c_n - 1$ is positive, and $x^{d+1} + Nx^d - 1$.
  \smallskip

  \noindent \textsc{Case 3:} $n \ge 2$ and $c_n = 1$. Fix $N \in \nn$ such that $N > 3 + \sum_{i=1}^{n-1} |c_i|$, and consider the decomposition
  \[
    f = \left[x^{k_1+2} + Nx^{k_1+1} + \sum_{i=1}^{n-2} c_ix^{k_i} + (c_{n-1} - 1)x^{k_{n-1}} + x^{k_n}\right] + \left[-x^{k_1+2} - Nx^{k_1+1} + x^{k_{n-1}}\right].
  \]
  After setting $d := k_1 - k_n$ and $d' := k_1 - k_{n-1}$ and multiplying the two summands by $x^{-k_n}$ and $-x^{-k_{n-1}}$, respectively, we obtain the polynomials $x^{d+2} + Nx^{d+1} + \dots + 1$ and $x^{d'+2} + Nx^{d'+1} - 1$.
  \smallskip

  Finally, let us argue that $S$ satisfies the hypothesis of Proposition~\ref{prop:coprime Goldbach ascent}, which will imply that $S \ldb x^{\pm 1} \rdb$ satisfies the Goldbach property. To do so, fix $s, s_1, s_2 \in S^*$. As the coefficient of $2s$ at $\min \supp \, 2s$ is at least $2$, either Case~1 or Case~2 provides decompositions $2s = p_N + q_N$ into irreducibles of $S$ for infinitely many $N \in \nn$. For distinct values of $N$, the irreducibles $p_N$ (resp., $q_N$) are not associates because they have the same support but distinct coefficients. On the other hand, since $\zz[x^{\pm 1}]$ is a unique factorization domain, only finitely many irreducibles of $S$ divide either $s_1$ or $s_2$ up to associates, and every other irreducible of $S$ is coprime to both $s_1$ and $s_2$. Hence $p_N$ is coprime to $s_1$ and $q_N$ is coprime to $s_2$ for all but finitely many of these $N$, as desired. \hfill $\blacksquare$
\end{example}

\medskip
%%%%%%%%%%%%%%%%%%%%%%%%%%%%%%%%%%%%%%
\subsection{Semisubtractive Semidomains}

Following~\cite{FGL25}, we say that a semidomain $S$ is \emph{semisubtractive} if for all $s_1, s_2 \in S$ there exists $s_3 \in S$ such that either $s_1 = s_2 + s_3$ or $s_2 = s_1 + s_3$.

\begin{cor} \label{cor:semisubtractive not antimatter}
  Let $S$ be an additively reduced and semisubtractive semidomain that is not additively antimatter. Then the equalities $\mathcal{A}_{+}(S) = S^\times = \{1\}$ hold, and $S$ is additively Furstenberg. Moreover, the following conditions are equivalent.
  \begin{enumerate}
    \item[(a)] $S$ satisfies the Goldbach property.
    \smallskip

    \item[(b)] $S[x^{\pm 1}]$ satisfies the Goldbach property.
    \smallskip

    \item[(c)] $S \ldb x^{\pm 1} \rdb$ satisfies the Goldbach property.
  \end{enumerate}
\end{cor}

\begin{proof}
  Let $a$ and $b$ be additive atoms of $S$. As $S$ is semisubtractive, we can assume, without loss of generality, that $a = b + c$ for some $c \in S$, and so $c = 0$. Therefore $S$ has exactly one additive atom, namely, $a$. On the other hand, as $\mathcal{A}_{+}(S)$ is nonempty, the argument given in the proof of the implication (a) $\Rightarrow$ (b) of Theorem~\ref{thm:Goldbach for Laurent series} shows that $S^\times \subseteq \mathcal{A}_{+}(S) = \{a\}$, from which we obtain that $\mathcal{A}_{+}(S) = S^\times = \{1\}$. Now, for each $s \in S^*$ with $s \neq 1$, the fact that $1 \in \mathcal{A}_{+}(S)$ allows us to use that $S$ is semisubtractive to write $s = 1 + s'$ for some $s' \in S$. Hence $S$ is additively Furstenberg. Finally, the equivalence of conditions~(a), (b), and~(c) follows from Corollary~\ref{cor:Goldbach ascent}.
\end{proof}

As an additively reduced semidomain that is additively antimatter cannot be additively Furstenberg, neither Corollary~\ref{cor:Goldbach ascent} nor the results of Section~\ref{sec:Laurent series} apply to additively antimatter semidomains. In order to study the ascent of the Goldbach property to semidomains of Laurent polynomials in this case, we consider semidomains in which every irreducible is the sum of two coprime nonzero elements. This condition holds, for instance, whenever every irreducible of $S$ is the sum of a unit and a nonzero element. We will also need the following lemma of Kaplan and Polo, which provides two sufficient conditions, in terms of exponents, for a Laurent polynomial to be monolithic.

\begin{lemma}[{\cite[Lemmas~3.2 and~3.3]{KP25}}] \label{lem:exponent monolithic}
  Let $S$ be an additively reduced semidomain, and let $f = \sum_{i=0}^n c_ix^{k_i} \in S[x^{\pm 1}]$ with $n \in \nn$. Then the following statements hold.
  \begin{enumerate}
    \item If either $k_1 < \frac{k_0 + k_n}{2}$, or $k_1 \le \frac{k_0 + k_n}{2}$ and $|\supp \, f| > 3$, then $f$ is monolithic.
    \smallskip

    \item If either $k_{n-1} > \frac{k_0 + k_n}{2}$, or $k_{n-1} \ge \frac{k_0 + k_n}{2}$ and $|\supp \, f| > 3$, then $f$ is monolithic.
  \end{enumerate}
\end{lemma}

We will use the following divisibility property repeatedly in the proof of Lemma~\ref{lem:coprime decompositions}.

\begin{lemma} \label{lem:semisubtractive divisibility}
  Let $S$ be an additively reduced and semisubtractive semidomain, and let $s_1, s_2, d \in S^*$ be such that $d \mid_S s_1$ and $d \mid_S s_1 + s_2$. Then $d \mid_S s_2$.
\end{lemma}

\begin{proof}
  Write $s_1 = de$ and $s_1 + s_2 = de'$ for some $e, e' \in S^*$. As $S$ is semisubtractive, there exists $t \in S$ such that either $e' = e + t$ or $e = e' + t$. If $e = e' + t$, then $s_1 = s_1 + s_2 + dt$, which is not possible because $S$ is additively reduced and $s_2 \neq 0$. Thus, $e' = e + t$, and so $s_1 + s_2 = s_1 + dt$, which implies that $s_2 = dt$.
\end{proof}

The following lemma provides the coprime decompositions we need in the proof of Theorem~\ref{thm:semisubtractive ascent}.

\begin{lemma} \label{lem:coprime decompositions}
  Let $S$ be an additively reduced semidomain satisfying the following conditions.
  \begin{enumerate}
    \item[(i)] $S$ is semisubtractive.
    \smallskip

    \item[(ii)] Every $p \in \mathcal{A}(S)$ can be written as $p = c+d$ for some $c,d \in S^*$ with $1 \in \gcd(c,d)$.
  \end{enumerate}
  In addition, let $s, s' \in S^*$ be such that each of them is the sum of two elements of $S^\times \cup \mathcal{A}(S)$. Then there exist $t_0, t_1, t_2, t_3 \in S^*$ such that $s = t_0 + t_2$ and $s' = t_1 + t_3$, while $1 \in \gcd(t_0, t_1)$ and $1 \in \gcd(t_2, t_3)$.
\end{lemma}

\begin{proof}
  Write $s = a_1 + a_2$ and $s' = b_1 + b_2$ for some $a_1, a_2, b_1, b_2 \in S^\times \cup \mathcal{A}(S)$. Since a nonunit common divisor of two elements of $S^\times \cup \mathcal{A}(S)$ must be an associate of both of them, any two such elements that are not associates are coprime. Hence if neither the pair $(a_1, b_1)$ nor the pair $(a_2, b_2)$ consists of associates, then we can take $(t_0, t_1, t_2, t_3) := (a_1, b_1, a_2, b_2)$. Similarly, we can take $(t_0, t_1, t_2, t_3) := (a_1, b_2, a_2, b_1)$ provided that neither the pair $(a_1, b_2)$ nor the pair $(a_2, b_1)$ consists of associates.

  Therefore we can assume that at least one of the pairs $(a_1, b_1)$ and $(a_2, b_2)$ consists of associates, and also that at least one of the pairs $(a_1, b_2)$ and $(a_2, b_1)$ consists of associates. One can readily check that, in each of the $4$ resulting possibilities, one of the elements $s$ and $s'$ is the sum of two associates of an element $p \in S^\times \cup \mathcal{A}(S)$, while the other one has a summand that is an associate of $p$. Hence, by symmetry, we can assume, after relabeling the elements $s$, $s'$, $a_1$, $a_2$, $b_1$, and $b_2$ if necessary, that $a_1 = p$, $b_1 = w_1p$, and $b_2 = w_2p$ for some $w_1, w_2 \in S^\times$. Observe that if $p$ is a unit, then so are $a_1$, $b_1$, and $b_2$, in which case $(t_0, t_1, t_2, t_3) := (a_1, b_1, a_2, b_2)$ satisfies the required conditions. Thus, we can further assume that $p \in \mathcal{A}(S)$, in which case condition~(ii) allows us to write $p = c+d$ for some $c,d \in S^*$ such that $1 \in \gcd(c,d)$. Before proceeding, it is convenient to argue the following claim.
  \smallskip

  \noindent \textsc{Claim.} The irreducible $p$ divides neither $c$ nor $d$.
  \smallskip

  \noindent \textsc{Proof of Claim.} Suppose, towards a contradiction, that $p \mid_S c$. As $p$ also divides $p = c+d$, it follows from Lemma~\ref{lem:semisubtractive divisibility} that $p \mid_S d$, whence $p$ is a nonunit common divisor of $c$ and $d$, which contradicts that $1 \in \gcd(c,d)$. Hence $p \nmid_S c$ and, by symmetry, $p \nmid_S d$, and so the claim is established.
  \smallskip

  Now we split the rest of the proof into the following two cases.
  \smallskip

  \noindent \textsc{Case 1:} $a_2$ and $p$ are not associates. We first argue that $a_2$ is coprime to either $c$ or $d$. This is clear if $a_2 \in S^\times$, so assume that $a_2 \in \mathcal{A}(S)$. If $a_2$ divided both $c$ and $d$, then it would also divide $p = c+d$, which is not possible as $a_2$ and $p$ are not associates. Hence $a_2$ does not divide one of $c$ and $d$, which implies that $a_2$ is coprime to it. By symmetry, we can assume that $1 \in \gcd(c, a_2)$, and set
  \[
    (t_0, t_1, t_2, t_3) := \big(p, \, w_1d + w_2p, \, a_2, \, w_1c\big).
  \]
  Observe that $t_0 + t_2 = s$ and $t_1 + t_3 = w_1(c+d) + w_2p = s'$. Since $1 \in \gcd(c, a_2)$, we see that $1 \in \gcd(t_2, t_3)$. To argue that $1 \in \gcd(t_0, t_1)$, let $e$ be a common divisor of $t_0$ and $t_1$. As $e$ divides both $w_2p$ and $t_1 = w_2p + w_1d$, Lemma~\ref{lem:semisubtractive divisibility} ensures that $e$ divides $w_1d$ and, therefore, $d$. This, in tandem with the fact that $e$ divides $p = d+c$, allows us to apply Lemma~\ref{lem:semisubtractive divisibility} once again to obtain that $e$ divides $c$. Thus, $e$ is a common divisor of $c$ and $d$, whence $e \in S^\times$, as desired.
  \smallskip

  \noindent \textsc{Case 2:} $a_2$ and $p$ are associates, and so $a_2 = w_3p$ for some $w_3 \in S^\times$. In this case, we set
  \[
    (t_0, t_1, t_2, t_3) := \big(c, \, w_1p + w_2c, \, d + w_3p, \, w_2d\big),
  \]
  so that $t_0 + t_2 = c + d + w_3p = s$ and $t_1 + t_3 = w_1p + w_2(c+d) = s'$. Let us first verify that $1 \in \gcd(t_0, t_1)$. To do so, let $e$ be a common divisor of $t_0$ and $t_1$. As $e$ divides both $w_2c$ and $t_1 = w_2c + w_1p$, Lemma~\ref{lem:semisubtractive divisibility} ensures that $e$ divides $w_1p$ and, therefore, $p$. Because $p$ is irreducible, either $e$ is a unit or $e$ is an associate of $p$, and the latter would imply that $p \mid_S c$, which is not possible by the established claim. Hence $e \in S^\times$. We can argue in a similar way that $1 \in \gcd(t_2, t_3)$. Indeed, if $e$ is a common divisor of $t_2$ and $t_3$, then $e$ divides both $d$ and $d + w_3p$, and Lemma~\ref{lem:semisubtractive divisibility} ensures that $e$ divides $w_3p$ and, therefore, $p$. As $p$ does not divide $d$, the element $e$ cannot be an associate of $p$, and so $e \in S^\times$, as desired.
\end{proof}

The following proposition reduces the problem of writing a Laurent polynomial as the sum of two irreducibles to that of finding coprime decompositions of its coefficients at the maximum and the minimum of its support. Its proof is similar to that of the implication (1) $\Rightarrow$ (2) in~\cite[Theorem~3.6]{KP25}.

\begin{prop} \label{prop:leading and trailing}
  Let $S$ be an additively reduced semidomain, and let $f = \sum_{i=0}^n c_ix^{k_i} \in S[x^{\pm 1}]$ be a Laurent polynomial that is not a monomial and is not a trinomial whose support is an arithmetic progression. Suppose that there exist $t_0, t_1, t_2, t_3 \in S^*$ satisfying the following conditions.
  \begin{enumerate}
    \item[(i)] $c_0 = t_0 + t_2$ and $c_n = t_1 + t_3$.
    \smallskip

    \item[(ii)] $1 \in \gcd(t_0, t_1)$ and $1 \in \gcd(t_2, t_3)$.
  \end{enumerate}
  Then $f$ is the sum of two irreducibles of $S[x^{\pm 1}]$.
\end{prop}

\begin{proof}
  Consider the sets $L := \big\{i \in \ldb 1, n-1 \rdb : k_i < \frac{k_0 + k_n}{2}\big\}$ and $H := \big\{i \in \ldb 1, n-1 \rdb : k_i > \frac{k_0 + k_n}{2}\big\}$, along with the Laurent polynomials
  \begin{equation} \label{eq:leading and trailing}
    g := t_0x^{k_0} + \sum_{i \in L} c_ix^{k_i} + t_1x^{k_n} \quad \text{ and } \quad h := t_2x^{k_0} + \sum_{i \in H} c_ix^{k_i} + t_3x^{k_n}.
  \end{equation}
  By condition~(ii), every common divisor of the coefficients of $g$ (resp., $h$) is a unit, and the same holds after adding further terms of $f$ to $g$ (resp., $h$). As a consequence, it follows from Lemma~\ref{lem:irreducibility criterion} that, in order to write $f$ as the sum of two irreducibles, it suffices to add each term of $f$ whose index belongs to neither $L$ nor $H$ to either $g$ or $h$ in such a way that both resulting summands are monolithic. With this in mind, we first argue the following claim.
  \smallskip

  \noindent \textsc{Claim.} The Laurent polynomials $g$ and $h$ in~\eqref{eq:leading and trailing} are monolithic.
  \smallskip

  \noindent \textsc{Proof of Claim.} Let $m$ be the second largest exponent of $g$. As $m$ is either $\max\{k_i : i \in L\}$ or $k_n$, the inequality $m < \frac{k_0 + k_n}{2}$ holds, which implies that $g$ is monolithic by part~(1) of Lemma~\ref{lem:exponent monolithic}. In a similar way, the second smallest exponent $m'$ of $h$ is either $\min\{k_i : i \in H\}$ or $k_0$, whence $m' > \frac{k_0 + k_n}{2}$ and $h$ is monolithic by part~(2) of Lemma~\ref{lem:exponent monolithic}. Thus, the claim is established.
  \smallskip

  There exists at most one index $j \in \ldb 1, n-1 \rdb$ such that $k_j = \frac{k_0 + k_n}{2}$. If no such index exists, then $L \cup H = \ldb 1, n-1 \rdb$, and so $f = g+h$, where $g$ and $h$ are as in~\eqref{eq:leading and trailing}, which means that the proposition follows from the established claim. Assume, therefore, that such an index $j$ exists. In this case, $n \ge 3$ because $f$ is not a trinomial whose support is an arithmetic progression, and so
  \[
    |\supp \, g| + |\supp \, h| = 4 + |L| + |H| = 4 + (n-2) = n+2 \ge 5.
  \]
  Hence either $|\supp \, g| \ge 3$ or $|\supp \, h| \ge 3$. Assume that $|\supp \, g| \ge 3$, as the other case follows \emph{mutatis mutandis}, and consider the Laurent polynomial $g' := g + c_jx^{k_j}$, which satisfies the equality $f = g' + h$. Observe that $|\supp \, g'| > 3$ and that $k_j$ is the second largest exponent of $g'$. Therefore $g'$ is monolithic by part~(1) of Lemma~\ref{lem:exponent monolithic}, which means that $f = g' + h$ is the sum of two irreducibles, as desired.
\end{proof}

We conclude this section by proving that, for semisubtractive semidomains in which every irreducible is the sum of two coprime nonzero elements, the Goldbach property ascends to semidomains of Laurent polynomials, perhaps except for the trinomials whose support is an arithmetic progression.

\begin{theorem} \label{thm:semisubtractive ascent}
  Let $S$ be an additively reduced semidomain satisfying the following conditions.
  \begin{enumerate}
    \item[(i)] $S$ is semisubtractive.
    \smallskip

    \item[(ii)] $S$ satisfies the Goldbach property.
    \smallskip

    \item[(iii)] Every $p \in \mathcal{A}(S)$ can be written as $p = c+d$ for some $c,d \in S^*$ with $1 \in \gcd(c,d)$.
  \end{enumerate}
  In addition, let $f$ be a nonzero nonunit of $S[x^{\pm 1}]$ that is not a trinomial whose support is an arithmetic progression. Then $2f$ is the sum of two irreducibles of $S[x^{\pm 1}]$.
\end{theorem}

\begin{proof}
  By condition~(ii), the element $2s$ is the sum of two elements of $S^\times \cup \mathcal{A}(S)$ for every $s \in S^*$. Now write $f = \sum_{i=0}^n c_ix^{k_i}$. If $f$ is a monomial, then $c_0$ is a nonzero nonunit of $S$, and so we can write $2c_0 = p+q$ for some $p,q \in \mathcal{A}(S)$, in which case both summands of $2f = [px^{k_0}] + [qx^{k_0}]$ are irreducible by part~(3) of Lemma~\ref{lem:supports}. Suppose, therefore, that $f$ is not a monomial, so that $n \ge 1$. As $S$ satisfies conditions~(i) and~(iii), we can apply Lemma~\ref{lem:coprime decompositions} to the elements $2c_0$ and $2c_n$ to obtain $t_0, t_1, t_2, t_3 \in S^*$ such that $2c_0 = t_0 + t_2$ and $2c_n = t_1 + t_3$, while $1 \in \gcd(t_0, t_1)$ and $1 \in \gcd(t_2, t_3)$. Finally, since $\supp \, 2f = \supp \, f$, it follows from Proposition~\ref{prop:leading and trailing} that $2f$ is the sum of two irreducibles, as desired.
\end{proof}

We conclude this paper with the following open question.

\begin{question}
  Let $S$ be an additively reduced semidomain satisfying the Goldbach (resp., strong Goldbach) property. Find natural and verifiable conditions on $S$ that guarantee that $S \ldb x^{\pm 1} \rdb$ also satisfies the Goldbach (resp., strong Goldbach) property.
\end{question}

\bigskip
\section*{Acknowledgments}

The collaboration leading to this paper took place as part of CrowdMath, a year-long online math research program hosted by MIT PRIMES and AoPS. The authors thank both MIT PRIMES and AoPS for making this collaboration possible. During the preparation of this paper, the first author was kindly supported by the NSF under the award DMS-2213323, while Harold Polo was kindly supported by the NSF through an Ascend Postdoctoral Fellowship under the award 2513588.

\bigskip
%%%%%%%%%%%%%%%%%%%%%
%%%%%%%%%%%%%%%%%%%%%

\end{document}